\documentclass[11pt]{amsart}
\usepackage[a4paper,margin=25mm]{geometry}
\usepackage{amsmath,amssymb,amsthm,mathtools}
\usepackage[hidelinks,pdftitle={},pdfauthor={},pdfcreator={},pdfsubject={},pdfkeywords={}]{hyperref}
\newtheorem{theorem}{Theorem}[section]
\newtheorem{lemma}[theorem]{Lemma}
\newtheorem{proposition}[theorem]{Proposition}

\theoremstyle{remark}
\newtheorem{remark}[theorem]{Remark}
\DeclareMathOperator{\Res}{Res}
\DeclareMathOperator{\ind}{ind}
\DeclareMathOperator{\ad}{ad}
\DeclareMathOperator{\End}{End}
\DeclareMathOperator{\Frac}{Frac}
\DeclareMathOperator{\Aut}{Aut}
\DeclareMathOperator{\diver}{div}

\newcommand{\M}{\mathcal M}
\newcommand{\n}{\mathfrak n}
\newcommand{\kk}{\Bbbk}
\title{Reduced enveloping algebras and the index of the\\ restricted Melikian algebra}
\author{Chao Ma}
\address{Independent Researcher, London, UK}
\email{raymond.ma@me.com}
\begin{document}
\begin{abstract}
Let $\M$ be the restricted Melikian algebra, a simple Lie algebra of
dimension $125$ over an algebraically closed field of characteristic $5$. By
the classification of Premet and Strade, $\M$ is the only restricted simple
Lie algebra in characteristic $p>3$ which is neither classical nor of Cartan
type. Its structure has been studied in some detail, but very little is known about
its representations with nonzero $p$-characters. In this paper we show that
$\M$ has index $3$ and that the first Kac--Weisfeiler conjecture holds for
$\M$, so that the maximal dimension of simple $\M$-modules equals $5^{61}$. We
also show that no reduced enveloping algebra of $\M$ is semisimple. As a
consequence, no coadjoint stabiliser of $\M$ is a torus and the toral
criterion of Premet and Skryabin cannot be used. Instead we work over a
five-dimensional transverse slice whose orbit under the automorphism group is
dense in $\M^*$. On this slice each reduced enveloping algebra is a matrix
algebra over an algebra of dimension $5^5$, for which we give an explicit
presentation.
\end{abstract}
\maketitle

\section{Introduction}

\subsection{}
Let $\kk$ be an algebraically closed field of characteristic $p>3$. The
classification of the finite-dimensional simple Lie algebras over $\kk$ was
completed by Premet and Strade in \cite{PrSt}. In the restricted case their
theorem says that such an algebra is either classical or of Cartan type
unless $p=5$, in which case there is one more possibility, the restricted
Melikian algebra $\M=M(1,1)$ \cite[Corollary~1.3]{PrSt}. The Melikian algebras
were discovered by Melikyan \cite{Me}, and $\M$, which has dimension $125$
\cite[Theorem~7.2.2 and Corollary~7.2.3]{St}, is the only restricted one
among them.

A good deal is known about the structure of $\M$. Kuznetsov proved that its
natural filtration is invariant under all automorphisms \cite{Ku}, while
Premet's classification of the simple Lie algebras of toral rank one implies
that every maximal torus of $\M$ is two-dimensional \cite{Pr94}. Skryabin
classified the one-dimensional tori of $\M$ up to conjugacy, computed their
centralisers and described the automorphism group of $\M$
\cite[Theorem~2.2]{Sk01}. In the final paper of their series Premet and
Strade constructed a nondegenerate invariant form on $\M$, proved that every
central extension of $\M$ splits and showed that the $p$-character of a simple
$\M$-module of dimension at most $125$ vanishes on the subspace of natural
degree at least $-2$ \cite[Propositions~6.1--6.3]{PrSt}.

The representation theory of $\M$, on the other hand, has hardly been
touched. Apart from the last result just quoted we are not aware of anything
known about the reduced enveloping algebras of $\M$ at nonzero
$p$-characters. The aim of this paper is to fill part of this gap. In
particular, we settle the first Kac--Weisfeiler conjecture for $\M$.

\subsection{}
Let us recall the conjecture. Let $\mathfrak g$ be an $n$-dimensional
restricted Lie algebra over $\kk$ with $p$-mapping $x\mapsto x^{[p]}$. The
elements $x^p-x^{[p]}$ with $x\in\mathfrak g$ generate a large central
subalgebra $Z_p(\mathfrak g)$ of $U(\mathfrak g)$, called the $p$-centre of
$\mathfrak g$, which is a polynomial algebra in $n$ variables (by the PBW
theorem, $U(\mathfrak g)$ is a free $Z_p(\mathfrak g)$-module of rank $p^n$).
To every simple $\mathfrak g$-module one can attach its $p$-character, that
is the linear function $\chi\in\mathfrak g^*$ such that each $x^p-x^{[p]}$ acts
as $\chi(x)^p$, and the simple modules with $p$-character $\chi$ are precisely
the simple modules over the reduced enveloping algebra
$u_\chi(\mathfrak g)=U(\mathfrak g)/(x^p-x^{[p]}-\chi(x)^p\,:\,x\in\mathfrak g)$.

Write $Z$ for the centre of $U(\mathfrak g)$ and $M(\mathfrak g)$ for the
maximal dimension of simple $\mathfrak g$-modules. It follows from results of
Zassenhaus \cite{Za} that $[\Frac Z:\Frac Z_p(\mathfrak g)]=p^r$ and
$M(\mathfrak g)=p^{(n-r)/2}$ for some integer $r\ge0$. The first
Kac--Weisfeiler conjecture predicts that $r=\ind\mathfrak g$, where the index
$\ind\mathfrak g$ is the smallest dimension of the coadjoint stabilisers
$\mathfrak g^\chi=\{x\in\mathfrak g:\chi([x,\mathfrak g])=0\}$. One inequality
is always true: Premet and Skryabin showed that
$M(\mathfrak g)\ge p^{(n-\ind\mathfrak g)/2}$. On the positive side, they also
proved that if some coadjoint stabiliser is a torus then equality holds, in
which case $u_\chi(\mathfrak g)$ is semisimple for all $\chi$ in a nonempty
open subset of $\mathfrak g^*$ \cite[Theorem~4.4 and \S5.4]{PS}. It was
conjectured in \cite{PS} that the converse should be true as well, i.e.\ that
$u_\chi(\mathfrak g)$ can be semisimple only if some coadjoint stabiliser is a
torus.

For the Lie algebra of a connected reductive group the toral criterion
applies under the standard hypotheses, simply because regular semisimple
elements have toral centralisers. The non-classical simple Lie algebras are a
different matter. Their automorphism groups are not reductive, there is no
analogue of the Kac--Weisfeiler reduction of an arbitrary $p$-character to a
nilpotent one, and their generic coadjoint stabilisers need not be tori. As
we shall see, for $\M$ no coadjoint stabiliser is a torus at all, so the
results of \cite{PS} give only the lower bound for $M(\M)$ and something else
is needed for the upper bound.

\subsection{}
From now on $p=5$. Let $B$ be the invariant form on $\M$ (we recall it in
Section~\ref{sec:algebra}) and for $X\in\M$ put
\[
 I_2(X)=\tfrac12B(X,X),\qquad I_6(X)=B(X,X^{[5]}),\qquad
 I_{26}(X)=B(X,X^{[25]}).
\]
Our first result is fairly easy.

\begin{theorem}\label{thm:index}
The restricted Melikian algebra has index $3$. The invariants $I_2$, $I_6$
and $I_{26}$ have linearly independent differentials on a nonempty open
subset of $\M$ and they are the symbols of central elements of $U(\M)$.
\end{theorem}

Indeed, the gradients of $I_2,I_6,I_{26}$ with respect to $B$ are $X$,
$X^{[5]}$ and $X^{[25]}$ (Lemma~\ref{lem:gradients}), so it suffices to find
a single point at which these three elements are linearly independent. A
suitable element of the centraliser of a two-dimensional torus does the job
(Proposition~\ref{prop:index}). The central elements are the Casimir element
of $B$ and two corrected fifth powers of it, which we construct in
Section~\ref{sec:fifth}.

Our second result shows that $\M$ is quite far from the situation covered by
the toral criterion.

\begin{theorem}\label{thm:nonss}
For every $\chi\in\M^*$ the reduced enveloping algebra $u_\chi(\M)$ is not
semisimple. In particular, no coadjoint stabiliser of $\M$ is a torus.
\end{theorem}

\noindent
Thus $\M$ satisfies the Premet--Skryabin conjecture, but only for the trivial
reason that neither of its two conditions holds. This also means that the
first Kac--Weisfeiler conjecture for $\M$ cannot be deduced from
\cite[Theorem~4.4]{PS}. Nevertheless, it holds.

\begin{theorem}\label{thm:kw1}
The maximal dimension of simple $\M$-modules is $5^{61}$, that is, the first
Kac--Weisfeiler conjecture holds for $\M$. Equivalently,
$[\Frac Z:\Frac Z_p(\M)]=5^3$.
\end{theorem}

\subsection{}
The proofs of Theorems~\ref{thm:nonss} and~\ref{thm:kw1} require more work.
The idea is to restrict attention to a transverse slice to the coadjoint
orbits. Consider the element $\Delta=\partial_x-x^4\partial_y$ of the
Witt--Jacobson subalgebra of $\M$ (the same element plays an important role in
the study of $W(2)$ in \cite{PS}). It acts on the truncated polynomial ring with a
single Jordan block and its centraliser in $\M$ is a five-dimensional
nilpotent Lie algebra of class three. To exploit this we introduce an
auxiliary grading of $\M$ in which $x$ and $y$ have weights $1$ and $5$. In
this grading $\Delta$ has degree $-1$ and the linear function $B(\Delta,-)$ is
homogeneous of degree $21$. This is what makes it possible to
apply Skryabin's criterion for admissible subalgebras \cite[Theorem~1.3]{Sk}
to the $60$-dimensional subalgebra $\n$ spanned by the components of
auxiliary degree at least $11$. As a result, along the affine slice
$B(\Delta,-)+B(S,-)$, where $S$ denotes the five-dimensional top component of
$\M$, every reduced enveloping algebra is a matrix algebra of size $5^{60}$
over an algebra $C_\chi$ of dimension $5^5$ (Lemma~\ref{lem:admissible}).
Since the automorphism group of $\M$ moves this slice onto a dense subset of
$\M^*$ (Lemma~\ref{lem:dense}), it is enough to understand the algebras
$C_\chi$.

The algebra $C_\chi$ is generated by five elements $v,d,a,w,t$ satisfying
\[
 [v,w]=a,\qquad[a,v]=d,\qquad[a,w]=t,\qquad d,t\ \text{central}.
\]
These relations are easy to get. The fifth-power relations are harder,
because the weight filtration determines the fifth powers of the generators
only up to a large number of lower terms. We find them using the central elements
of Theorem~\ref{thm:index} together with an anti-automorphism of $C_\chi$
coming from the Frobenius trace of $u_\chi(\M)$ (Section~\ref{sec:fifth}). The
resulting presentation contains the relation $d^5=t+\sigma_d$ with $\sigma_d$
a scalar, which ties the two central generators together. Once $d$ is
inverted, $C_\chi$ admits the derivation $d\mapsto d$, $v\mapsto v$,
$w\mapsto-w+(t/d)v$, $a,t\mapsto0$, which does not vanish on the centre.
Since every derivation of a semisimple algebra is inner (and therefore kills
the centre), $C_\chi$ cannot be semisimple. Theorem~\ref{thm:nonss} then
follows from the fact that the set of $p$-characters with semisimple reduced
enveloping algebra is open. The same presentation shows that every simple
$C_\chi$-module is a module over a truncated Weyl algebra in two of the
generators, hence has dimension at most five. Combined with the lower bound of
Premet and Skryabin this gives Theorem~\ref{thm:kw1}.

\subsection{}
Several natural questions remain open. By Lemma~\ref{lem:gradients},
Proposition~\ref{prop:index} and \cite[Theorem~5.4]{Sk02}, the field
$\kk(\M^*)^\M$ of invariant rational functions is generated by
$I_2,I_6,I_{26}$ over its subfield of fifth powers. We do not know generators
of the ring $S(\M)^\M$ over its fifth powers, nor do we have a presentation of
$Z$ similar to the one obtained for the centre of $U(W(2))$ in \cite{PrMa}.
The Azumaya locus of $Z$ is also unknown to us, although over the slice the remark at
the end of Section~\ref{sec:kw1} describes where the simple modules of
dimension $5^{61}$ occur.

The paper is organised as follows. In Section~\ref{sec:algebra} we recall the
definition of $\M$ together with its two gradings, the invariant form and the
automorphism group. Theorem~\ref{thm:index} is proved in
Section~\ref{sec:index}. The slice and its density are discussed in
Section~\ref{sec:slice}, the Whittaker reduction in Section~\ref{sec:whittaker}
and the relations of $C_\chi$ in Section~\ref{sec:fifth}. Finally,
Theorems~\ref{thm:nonss} and~\ref{thm:kw1} are proved in
Sections~\ref{sec:nonss} and~\ref{sec:kw1}.

\section{The algebra}\label{sec:algebra}

Most of the facts about $\M$ recalled in this section can be found in
\cite{St}, \cite{Sk01} and \cite{PrSt}. The only addition is an auxiliary
grading of $\M$ (see \ref{ss:grading}), on which Sections~\ref{sec:slice}--\ref{sec:fifth}
are based.

\subsection{}
Let $A=\kk[x,y]/(x^5,y^5)$ be the truncated polynomial ring in two variables
and let $W=AD_1\oplus AD_2$, where $D_1=\partial_x$ and $D_2=\partial_y$, be
the Witt--Jacobson Lie algebra of all derivations of $A$. We write
$\widetilde W$ for a second copy of $W$ and $\widetilde D$ for the copy of
$D\in W$. As a vector space, the Melikian algebra is
$\M=A\oplus W\oplus\widetilde W$. The bracket on $W$ is the usual bracket of
vector fields, while the remaining brackets are given by
\begin{equation}\label{eq:brackets}
\begin{gathered}
 [D,f]=D(f)-2\diver(D)f,\qquad
 [D,\widetilde E]=\widetilde{[D,E]}+2\diver(D)\widetilde E,\qquad
 [f,\widetilde E]=fE,\\
 [\widetilde E,\widetilde F]=\det(E,F),\qquad
 [f,g]=2(gf_y-fg_y)\widetilde D_1+2(fg_x-gf_x)\widetilde D_2
\end{gathered}
\end{equation}
for all $f,g\in A$ and $D,E,F\in W$. Here $\det(E,F)=E(x)F(y)-E(y)F(x)$ and
the subscripts denote partial derivatives. We prefer to work with the
ordinary monomials $x^by^c$, $0\le b,c\le4$, rather than the divided powers
used in \cite{St} (in height one the two bases differ only by the units
$b!c!$). For the definition of $\M$ and a proof of its simplicity we refer to
\cite[(4.3.1), Lemma~4.3.1 and Theorem~4.3.3]{St}.

The algebra $\M$ is centreless and all its derivations are inner
\cite[Theorem~7.1.4]{St}. Hence $\M$ carries a unique $5$-mapping,
namely the map $X\mapsto X^{[5]}$ for which $\ad(X^{[5]})=(\ad X)^5$
\cite[Corollary~7.2.3]{St}. On the subalgebra $W$ it is given by
$D^{[5]}=D^5$, the fifth power of $D$ as a differential operator.

\subsection{}\label{ss:grading}
Giving $x$ and $y$ degree $3$ we obtain the natural grading of $\M$, in which
the elements $x^by^c$, $x^by^cD_i$ and $x^by^c\widetilde D_i$ have degrees
$3(b+c)-2$, $3(b+c)-3$ and $3(b+c)-1$ respectively. We write $\M(j)$ for the
homogeneous components of this grading. They are nonzero for $-3\le j\le23$,
and we put
\[
 P=\bigoplus_{j\ge0}\M(j),\qquad S=\bigoplus_{j\ge21}\M(j).
\]
One checks easily that $\dim P=120$ and $\dim S=5$. The component $\M(0)$ is
spanned by the four fields $x_iD_j$ (where $x_1=x$ and $x_2=y$), so that
$\M(0)\cong\mathfrak{gl}_2$.

We shall also need a second grading of $\M$, which we call the
\emph{auxiliary grading}. It is obtained by giving $x$ and $y$ the weights
$1$ and $5$ and shifting the five blocks $A$, $AD_1$, $AD_2$,
$A\widetilde D_1$, $A\widetilde D_2$ by
\begin{equation}\label{eq:shifts}
 -2,\qquad-1,\qquad-5,\qquad1,\qquad-3
\end{equation}
respectively. We write $\M_i$ for the homogeneous components of the auxiliary
grading. They are nonzero for $-5\le i\le25$. A direct check based on
\eqref{eq:brackets} shows that $[\M_i,\M_j]\subseteq\M_{i+j}$ for all $i,j$.
Since $\M$ is centreless and $\ad(X^{[5]})=(\ad X)^5$, it follows that
$\M_i^{[5]}\subseteq\M_{5i}$ as well. (We shall see in Section~\ref{sec:slice}
why the weights $1$ and $5$ are the right choice.)

\subsection{}
Let $\Res\colon A\to\kk$ be the linear function which picks out the
coefficient of $x^4y^4$. We define a symmetric bilinear form $B$ on $\M$ by
setting
\begin{equation}\label{eq:form}
 B(f,g)=\Res(fg),\qquad B(fD_1,g\widetilde D_2)=\Res(fg),\qquad
 B(fD_2,g\widetilde D_1)=-\Res(fg),
\end{equation}
all other pairings between the blocks being zero. The form $B$ is
nondegenerate because $\Res(x^by^c\cdot x^{4-b}y^{4-c})=1$ while $\Res$
vanishes on all other products of monomials. Note that
$B(D,\widetilde F)=\Res\det(D,F)$ for all $D,F\in W$, whereas
$B(A,W)=B(A,\widetilde W)=B(W,W)=B(\widetilde W,\widetilde W)=0$.

\begin{lemma}\label{lem:invariant}
The form $B$ is invariant: $B([r,s],u)+B(s,[r,u])=0$ for all
$r,s,u\in\M$.
\end{lemma}

\begin{proof}
We shall need two identities. For $D\in W$ and $h\in A$,
\begin{equation}\label{eq:parts}
 \Res\bigl(D(h)+\diver(D)h\bigr)=\Res\bigl(\diver(hD)\bigr)=0,
\end{equation}
since $\Res(\partial_xu)=\Res(\partial_yu)=0$ for $u\in A$. For
$D,E,F\in W$, the Lie derivative of the volume form
$\operatorname{vol}(E,F)=\det(E,F)$ is $\diver(D)\operatorname{vol}$, so
\begin{equation}\label{eq:vol}
 \det([D,E],F)+\det(E,[D,F])=D\bigl(\det(E,F)\bigr)-\diver(D)\det(E,F).
\end{equation}
It suffices to take $r,s,u$ in the blocks $A$, $W$, $\widetilde W$. By the
block structure of \eqref{eq:brackets} and of $B$, both terms vanish
identically except in the following five cases.

(a) $r=D\in W$, $s=f$, $u=g\in A$. The sum is
$\Res\bigl(D(fg)-4\diver(D)fg\bigr)$. It is zero by \eqref{eq:parts}
because $-4=1$ in $\kk$.

(b) $r=D\in W$, $s=E\in W$, $u=\widetilde F$. The sum is
$\Res\bigl(\det([D,E],F)+\det(E,[D,F])+2\diver(D)\det(E,F)\bigr)$, which by
\eqref{eq:vol} equals $\Res\bigl(D(h)+\diver(D)h\bigr)$ with $h=\det(E,F)$, hence
is zero by \eqref{eq:parts}. The case $s=\widetilde E$, $u=F$ is the same
computation.

(c) $r=f\in A$, $s=g\in A$, $u=D=P\partial_x+Q\partial_y\in W$. Here
$[f,g]=\widetilde G$ with $G=2(gf_y-fg_y)\partial_x+2(fg_x-gf_x)\partial_y$,
so $B([f,g],D)=\Res\det(D,G)=\Res\bigl(2P(fg_x-gf_x)+2Q(fg_y-gf_y)\bigr)
=\Res\bigl(2fD(g)-2gD(f)\bigr)$ and
$B(g,[f,D])=-\Res\bigl(gD(f)-2\diver(D)fg\bigr)$. By \eqref{eq:parts} applied
to $h=fg$, $\Res(fD(g))=-\Res(gD(f))-\Res(\diver(D)fg)$ and the sum becomes
$\Res\bigl(-5gD(f)\bigr)=0$.

(d) $r=f\in A$, $s=\widetilde E$, $u=\widetilde F$. The sum is
$\Res\det(fE,F)+\Res\det(fF,E)=\Res\bigl(f\det(E,F)-f\det(E,F)\bigr)=0$.

(e) $r=\widetilde E$, $s=\widetilde F$, $u=g\in A$. The sum is
$\Res\bigl(g\det(E,F)\bigr)-\Res\det(gE,F)=0$.

In every other case one of $[r,s]$, $[r,u]$ lies in a block that $B$ pairs
trivially with the remaining argument. The remaining orderings of (c)--(e)
follow from these by the skew symmetry of the bracket and the symmetry of
$B$.
\end{proof}

This is, up to normalisation, the form constructed by Premet and Strade in
\cite[Proposition~6.1]{PrSt}. It is immediate from \eqref{eq:form} that $B$
pairs $\M(i)$ with $\M(20-i)$ and $\M_i$ with $\M_{20-i}$, a fact we shall
use repeatedly.

\subsection{}\label{ss:aut}
We now turn to the automorphism group of $\M$. By a result of Kuznetsov, the
natural filtration $\M_{(j)}=\bigoplus_{i\ge j}\M(i)$ is invariant under
$\Aut\M$ \cite{Ku}. Much more precise information is due to Skryabin
\cite[Theorem~2.2]{Sk01}. He proved that $\Aut\M$ maps onto
$\mathrm{GL}(\M_{(-1)}/\M_{(0)})\cong\mathrm{GL}_2$. Moreover, if for $j>0$ we
denote by $\Aut_j\M$ the subgroup of all automorphisms inducing the identity
on every quotient $\M_{(i)}/\M_{(i+j)}$, then
$\Aut_j\M/\Aut_{j+1}\M\cong\M(j)$. The isomorphism sends $\theta$ to the
element $Y\in\M(j)$ for which $\ad Y$ is the map induced by
$\theta-\mathrm{Id}$. In particular, $\dim\Aut\M=\dim P=120$.

Since every derivation of $\M$ is inner and $\Aut\M$ preserves
$\M_{(0)}=P$, the Lie algebra of the algebraic group $\Aut\M$ consists of
elements $\ad X$ with $[X,P]\subseteq P$. But $P$ is a maximal subalgebra of
$\M$ which is not an ideal, hence coincides with its normaliser. Thus
$\operatorname{Lie}(\Aut\M)\subseteq\ad P$. Comparing dimensions we obtain
\begin{equation}\label{eq:LieAut}
 \operatorname{Lie}(\Aut\M)=\ad P.
\end{equation}
Finally, since $\M$ is centreless, every automorphism $\theta$ of $\M$
preserves the $5$-mapping and therefore induces an isomorphism
$u_\chi(\M)\cong u_{\theta\cdot\chi}(\M)$ for every $\chi\in\M^*$.

\section{The index}\label{sec:index}

In this section we prove Theorem~\ref{thm:index}, apart from the
construction of the central elements, which is postponed to
Section~\ref{sec:fifth}. The upper bound for $\ind\M$ comes from a
two-dimensional torus and its centraliser, the lower bound from the three
invariants $I_2$, $I_6$ and $I_{26}$ defined in \S1.3.

\begin{lemma}\label{lem:gradients}
With respect to $B$ the gradients of $I_2$, $I_6$ and $I_{26}$ at $X$ are
$X$, $X^{[5]}$ and $X^{[25]}$. Each of them lies in the centraliser of $X$.
\end{lemma}

\begin{proof}
The gradient of $I_2$ is obviously $X$. By Jacobson's formula the coefficient
of $\varepsilon$ in $(X+\varepsilon Y)^{[5]}$ is $(\ad X)^4(Y)$. Hence the
derivative of $I_6$ at $X$ in the direction $Y$ equals
$B(Y,X^{[5]})+B(X,(\ad X)^4Y)$. The second term vanishes by invariance of
$B$, hence the gradient of $I_6$ is $X^{[5]}$. Applying the same argument to
$X^{[25]}=(X^{[5]})^{[5]}$ we get the gradient of $I_{26}$. Each of the
three gradients has the form $X^{[5^k]}$ and therefore commutes with $X$.
\end{proof}

By invariance of $B$, the centraliser of $X$ is the coadjoint stabiliser of
$B(X,-)$ under the identification $\M\cong\M^*$, $Y\mapsto B(Y,-)$. Now
suppose that the three gradients are linearly independent at some point.
Then they are linearly independent on a nonempty open subset of $\M$. This
subset meets the open set of all elements whose centraliser has minimal
dimension. Lemma~\ref{lem:gradients} then shows that this minimal dimension
is at least three, i.e.\ $\ind\M\ge3$. So for the lower bound it is enough to
exhibit one good point.

\subsection{}
To find such a point we use a torus. Put $\varepsilon_1=1+x$ and
$\varepsilon_2=1+y$. These are units of $A$ with $\varepsilon_i^5=1$. The
fields $T_1=\varepsilon_1D_1$ and $T_2=\varepsilon_2D_2$ commute and satisfy
$T_i^{[5]}=T_i$. They therefore span a two-dimensional torus $\mathfrak t$ (which is
a maximal torus of $\M$ by \cite{Pr94}). In the basis
$\varepsilon_1^b\varepsilon_2^c$ of $A$ the torus acts diagonally with weights
$(b,c)\in\mathbf F_5^2$. Each of the five blocks $A$, $AD_1$, $AD_2$,
$A\widetilde D_1$, $A\widetilde D_2$ is a free $A$-module on one generator
$u\in\{1_A,D_1,D_2,\widetilde D_1,\widetilde D_2\}$ which is a
$\mathfrak t$-weight vector. Moreover \eqref{eq:brackets} gives
$[T_i,fu]=T_i(f)u+f[T_i,u]$ for $f\in A$. Consequently each block has exactly
one basis vector $\varepsilon_1^b\varepsilon_2^cu$ of each weight in
$\mathbf F_5^2$, so that every $\mathfrak t$-weight space of $\M$ is
five-dimensional. A short computation shows that the zero weight space is
\[
 H=\kk T_1\oplus\kk T_2\oplus\kk h\oplus\kk b\oplus\kk c,\qquad
 h=\varepsilon_1^2\varepsilon_2^2,\quad
 b=\varepsilon_1^4\varepsilon_2^3\widetilde D_1,\quad
 c=\varepsilon_1^3\varepsilon_2^4\widetilde D_2,
\]
with brackets
\begin{equation}\label{eq:Hbrackets}
 [b,c]=h,\qquad[h,b]=T_1,\qquad[h,c]=T_2,\qquad
 [\mathfrak t,H]=0
\end{equation}
coming from \eqref{eq:brackets}. In particular, the centre of $H$ is
$\mathfrak t$. Since $b$ commutes with $\mathfrak t$ and $(\ad_Hb)^3=0$, the
element $b^{[5]}$ lies in $\mathfrak t$ and we may write
$b^{[5]}=\alpha T_1+\beta T_2$ with $\alpha,\beta\in\kk$.

\begin{proposition}\label{prop:index}
$\ind\M=3$.
\end{proposition}

\begin{proof}
For $\lambda,\mu\in\kk$ put $X=b+\lambda T_1+\mu T_2$ and
$\lambda'=\lambda^5+\alpha$, $\mu'=\mu^5+\beta$. As $b$ commutes with
$\mathfrak t$, Jacobson's formula gives
\[
 X^{[5]}=\lambda'T_1+\mu'T_2,\qquad
 X^{[25]}=\lambda'^5T_1+\mu'^5T_2.
\]
We choose $\lambda$ and $\mu$ in such a way that
$\lambda'\mu'^5-\lambda'^5\mu'\ne0$ (this is possible because the left-hand
side is a nonzero polynomial in $\lambda$ and $\mu$). Then $X^{[5]}$ and
$X^{[25]}$ span $\mathfrak t$. Any element centralising $X$ must centralise
$\mathfrak t$, hence lies in $H$. By \eqref{eq:Hbrackets} the
centraliser of $X$ in $H$ is $\mathfrak t\oplus\kk b$. This shows that
$\ind\M\le3$. On the other hand, $X$, $X^{[5]}$ and $X^{[25]}$ are linearly
independent at this point, because $X$ has a nonzero $b$-component while the
other two span $\mathfrak t$. By Lemma~\ref{lem:gradients} and the remark
following it, $\ind\M\ge3$.
\end{proof}

This completes the proof of Theorem~\ref{thm:index}, except for the
central elements, which are constructed in Section~\ref{sec:fifth}.

\section{A regular nilpotent slice}\label{sec:slice}

In this section we find a nilpotent element of $\M$ whose centraliser is as
small as possible and use it to build an affine slice in $\M^*$ which meets
almost all coadjoint orbits.

\subsection{}
Let $\Delta=D_1-x^4D_2$. Ordering the monomials of $A$ by the integer $b+5c$
we see that
\[
 \Delta(x^by^c)=
 \begin{cases} bx^{b-1}y^c,& b>0,\\ -cx^4y^{c-1},& b=0,\end{cases}
\]
so $\Delta$ sends each nonconstant monomial to a nonzero multiple of its
predecessor. In other words, $\Delta$ acts on $A$ with a single Jordan block
of size $25$. In particular $\Delta^{[5]}=D_2$ and $\Delta^{[25]}=0$. (This
is where the weights $1$ and $5$ of the auxiliary grading come from: $\Delta$
lowers the integer $b+5c$ by one.) The fields $\Delta$ and $D_2$ form an
$A$-basis of $W$. As they commute and have divergence zero, it follows from
\eqref{eq:brackets} that $\ad\Delta$ has five Jordan blocks of size $25$ on
$\M$. Therefore its centraliser is five-dimensional, with basis
\begin{equation}\label{eq:centraliser}
 v_0=\widetilde\Delta,\qquad d_0=\Delta,\qquad a_0=1_A,\qquad
 w_0=\widetilde D_2,\qquad t_0=D_2
\end{equation}
of auxiliary degrees $1,-1,-2,-3,-5$. The brackets are
\begin{equation}\label{eq:nilbrackets}
 [v_0,w_0]=a_0,\qquad[a_0,v_0]=d_0,\qquad[a_0,w_0]=t_0,
\end{equation}
with $d_0$ and $t_0$ central. (We stress that $1_A\in A\subset\M$ is not the
unit of $U(\M)$.) The five elements \eqref{eq:centraliser} have linearly
independent components in the naturally negative part
$\M(-3)\oplus\M(-2)\oplus\M(-1)$. Consequently the centraliser of $\Delta$ meets $P$
trivially. Hence
\begin{equation}\label{eq:transverse}
 [P,\Delta]=[\M,\Delta],\qquad \M=[\M,\Delta]\oplus S.
\end{equation}
To see the second equality, observe that the top vectors of the five Jordan
chains are the products of $x^4y^4$ with $1_A$, $\Delta$, $D_2$,
$\widetilde\Delta$ and $\widetilde D_2$. These vectors span $S$ because
$x^4y^4\Delta=x^4y^4D_1$.

Now put $\xi_0=B(\Delta,-)$. We call the affine subspace
\[
 \Xi=\xi_0+B(S,-)\subset\M^*
\]
the \emph{slice}. The only nonzero values of $\xi_0$ on monomials are
$\xi_0(y^4\widetilde D_1)=\xi_0(x^4y^4\widetilde D_2)=1$. Both vectors
have auxiliary degree $21$. Every character in $\Xi$ restricts to $P$ in the
same way as $\xi_0$, whereas its values on the five naturally negative basis
vectors are arbitrary.

The following lemma allows us to pass from characters in $\Xi$ to arbitrary
characters.

\begin{lemma}\label{lem:dense}
The set $\Aut\M\cdot\Xi$ is dense in $\M^*$.
\end{lemma}

\begin{proof}
Consider the morphism $\Aut\M\times S\to\M^*$ given by
$(\theta,s)\mapsto\theta\cdot(\xi_0+B(s,-))$. By \eqref{eq:LieAut} its
differential at $(1,0)$ has image $\ad^*(P)\xi_0+B(S,-)$. By invariance of
$B$ this is the image under $Y\mapsto B(Y,-)$ of $[P,\Delta]+S$. But
$[P,\Delta]+S=\M$ by \eqref{eq:transverse}. Hence the differential is
surjective and the morphism is dominant.
\end{proof}

\section{The Whittaker reduction}\label{sec:whittaker}

From now on $\chi$ lies in the slice $\Xi$. Our aim is to replace $u_\chi(\M)$
by a much smaller algebra $C_\chi$ with the same representation theory. This
is done by a version of the Whittaker (or Gelfand--Graev) construction, the
role of the nilradical being played by a $60$-dimensional subalgebra
on which $\chi$ restricts to a character.

\subsection{}
Let $\n=\bigoplus_{i\ge11}\M_i$. Counting the shifted copies
\eqref{eq:shifts} of the $25$ monomials one finds that $\dim\n=60$. Since the
auxiliary grading is additive on brackets, $\n$ is a nilpotent subalgebra
with $[\n,\n]\subseteq\bigoplus_{i\ge22}\M_i$. As
$\M_i^{[5]}\subseteq\M_{5i}$ and no auxiliary degree exceeds $25$, we also
have $\n^{[5]}=0$. In particular, $\n$ is a restricted subalgebra of $\M$.
Given $\chi\in\Xi$ we denote by $\mathfrak m_\chi$ the left ideal of
$u_\chi(\M)$ generated by all $z-\chi(z)$ with $z\in\n$ and put
\[
 N_\chi=u_\chi(\M)/\mathfrak m_\chi,\qquad
 C_\chi=\End_{u_\chi(\M)}(N_\chi)^{\mathrm{op}}.
\]
The next lemma is the main reason for introducing the auxiliary grading.

\begin{lemma}\label{lem:admissible}
For every $\chi\in\Xi$ one has $u_\chi(\M)\cong\mathrm{Mat}_{5^{60}}(C_\chi)$
and $\dim C_\chi=5^5$.
\end{lemma}

\begin{proof}
We use the criterion of Skryabin \cite[Theorem~1.3]{Sk}. Recall that a
restricted subalgebra $\n$ of $\M$ is called $\chi$-admissible if it is
$[p]$-nilpotent, if $\chi$ vanishes on the $[p]$-closure of $[\n,\n]$ and if
every $u_\chi(\M)$-module is free over $u_\chi(\n)$. Skryabin's theorem says
that $\n$ is $\chi$-admissible as soon as the first two of these conditions,
called $(\xi1)$ and $(\xi2)$, hold together with conditions (b1)--(b6) below
for a decreasing filtration $(\mathfrak g_i)$ of $\M$ and an integer $r>0$. We
take $\mathfrak g_i=\bigoplus_{j\ge i}\M_j$ and $r=21$.

First we note that $\chi(\M_i)=0$ for $i\ge22$. Indeed $\xi_0$ is nonzero only
in auxiliary degree $21$, since $B$ pairs $\M_{-1}$ with $\M_{21}$. The
linear functions $B(s,-)$ with $s\in S$ vanish outside the naturally negative
part $\M(-3)\oplus\M(-2)\oplus\M(-1)$. This part is spanned by $1_A$, $D_1$,
$D_2$, $\widetilde D_1$, $\widetilde D_2$ and lies in auxiliary
degrees at most $1$. For the same reason $\chi$ agrees with $\xi_0$ on
$\M_{21}$.

\emph{$(\xi1)$ and $(\xi2)$.} We have seen that $\n^{[5]}=0$ and
$[\n,\n]\subseteq\mathfrak g_{22}$. The $[p]$-closure of $[\n,\n]$ is
contained in $\mathfrak g_{22}$, on which $\chi$ vanishes.

\emph{(b1)--(b4).} The filtration satisfies
$[\mathfrak g_i,\mathfrak g_j]\subseteq\mathfrak g_{i+j}$ and
$\mathfrak g_i=0$ for $i>25$, as required in (b1). Condition (b2) asks that
$\n\subseteq\mathfrak g_1$ and is clear. Conditions (b3) and (b4) ask that
$\mathfrak g_{21}$ is a $[p]$-nilpotent restricted subalgebra and that $\chi$
vanishes on $\mathfrak g_{21}^{[5]}$. Both hold because
$\mathfrak g_{21}^{[5]}\subseteq\mathfrak g_{105}=0$.

\emph{(b5).} If $i+j>21$, then
$[\mathfrak g_i,\mathfrak g_j]\subseteq\mathfrak g_{22}$. This space is
contained in $\n$ and $\chi$ vanishes on it.

\emph{(b6).} This condition asks that $\chi([y,\mathfrak g_{21-i}])\ne0$
whenever $y\in\n\cap\mathfrak g_i$ and $y\notin\mathfrak g_{i+1}$. Write
$y=z+y'$ with $0\ne z\in\M_i$ and $y'\in\mathfrak g_{i+1}$. For
$Y\in\M_{21-i}$ the element $[y',Y]$ lies in $\mathfrak g_{22}$, so
$\chi([y,Y])=\chi([z,Y])=\xi_0([z,Y])$. By invariance of $B$,
\[
 \xi_0([z,Y])=B(\Delta,[z,Y])=B([\Delta,z],Y).
\]
The centraliser of $\Delta$ is spanned by the elements \eqref{eq:centraliser},
whose auxiliary degrees are at most $1$. It follows that $\ad\Delta$ is
injective on $\n$.
Hence $[\Delta,z]$ is a nonzero element of $\M_{i-1}$. As $B$ pairs $\M_{i-1}$
perfectly with $\M_{21-i}$, there is $Y\in\M_{21-i}$ with $B([\Delta,z],Y)\ne0$.

Thus $\n$ is $\chi$-admissible. By a theorem of Premet, recalled in
\cite[\S1]{Sk} before Proposition~1.1, the module $N_\chi$ is then a
projective generator of the category of $u_\chi(\M)$-modules and
$u_\chi(\M)\cong\mathrm{Mat}_{5^{60}}(C_\chi)$, where $60=\dim\n$. Since
$\dim u_\chi(\M)=5^{125}$ and $(5^{60})^2=5^{120}$, comparing dimensions gives
$\dim C_\chi=5^5$.
\end{proof}

\subsection{}
In order to describe $C_\chi$ we need a filtration. Order a basis of
$\bigoplus_{i<11}\M_i$ before a basis of $\n$. By the restricted PBW theorem
the ordered monomials in the $65$ complementary basis vectors with exponents
at most four form a basis of $N_\chi$. We give a homogeneous vector of
auxiliary degree $i$ the \emph{weight} $21-i$.\footnote{This is the analogue
of the Kazhdan filtration used by Premet for finite $W$-algebras \cite{Pr02}:
the character is concentrated in weight zero and commutators lower the weight
by $21$.} Then the complementary vectors have weight at least $11$. If $X$
and $Y$ have weights $u$ and $u'$, the bracket $[X,Y]$ has weight
$21-(21-u)-(21-u')=u+u'-21$, so that commutators lower the weight by $21$.
The restriction of $\chi$ to $\n$ vanishes on all $\M_i$
with $i\ne21$, i.e.\ it is supported in weight zero. The weight defines
increasing filtrations of $N_\chi$ and of $C_\chi$.

It will be convenient to let $\chi$ vary over $\Xi$ and to work over the
polynomial ring
\[
 R=\kk[\sigma_v,\sigma_d,\sigma_a,\sigma_w,\sigma_t],\qquad
 \sigma_x=\chi(x_0)^5,
\]
whose variables, for $x_0$ in \eqref{eq:centraliser}, have weights
$100,110,115,120,130$. We write $U_R$ for the reduced enveloping algebra of
$\M$ over $R$ attached to the generic point of $\Xi$. We define $\mathfrak m$,
$N_R$ and $C_R$ in the same way as $\mathfrak m_\chi$, $N_\chi$ and $C_\chi$.
The group $\mu_{21}$ of automorphisms of $\M$ acting by $\zeta^i$ on $\M_i$
fixes $\xi_0$ and acts on $\Xi$ and on $R$. We call the resulting characters
of $\mu_{21}$ the \emph{grading characters} and record them by weights
modulo $21$.

\subsection{}
We now construct generators of $C_\chi$, one for each element $x_0$ of the
basis \eqref{eq:centraliser}. The element $x_0$ itself does not quite work,
because its commutators with $\n$ need not act on $\bar1$ by scalars, so we
have to correct it by a quadratic term. Let $\delta$ be the auxiliary degree
of $x_0$ and consider the degrees $j$ with $11\le j\le10-\delta$. For each
such $j$ choose bases $n_\alpha$ of $\M_j$ and $y_\alpha$ of $\M_{21-j}$, dual
with respect to $\xi_0([n_\alpha,y_\beta])$. Write
$[n_\alpha,x_0]=\sum_\beta m_{\alpha\beta}y_\beta$ in $N_\chi$. Since
$[\M_j,x_0]\subseteq\M_{j+\delta}$, which lies in $\n$ when $j+\delta\ge11$,
these are the only commutators of $x_0$ with $\n$ which do not act on $\bar1$
by constants. The matrix $(m_{\alpha\beta})$ is symmetric. Indeed, by the
Jacobi identity the difference of two symmetric entries is $\xi_0([c,x_0])$
with $c=[n_\beta,n_\alpha]$. By invariance of $B$ and since $x_0$ commutes with
$\Delta$,
\[
 \xi_0([c,x_0])=B(\Delta,[c,x_0])=-B([c,\Delta],x_0)=-B(c,[\Delta,x_0])=0.
\]
Put
\begin{equation}\label{eq:theta}
 \Theta_{x_0}=x_0-\tfrac12\sum_{\alpha,\beta}m_{\alpha\beta}y_\alpha y_\beta,
\end{equation}
the quadratic expression being symmetrised. On the quadratic term $n_\alpha$
acts in $N_\chi$ as the derivation sending $y_\beta$ to
$\xi_0([n_\alpha,y_\beta])$. A further commutator has auxiliary degree at
least $11+6+6=23$ and hence lies in $\n\cap\ker\chi$. Consequently $[\n,\Theta_{x_0}]$
annihilates the image $\bar1$ of $1$ in $N_\chi$ and right multiplication by
$\Theta_{x_0}\bar1$ defines an element of $C_\chi$. We denote the elements
obtained in this way from $v_0,d_0,a_0,w_0,t_0$ by $v,d,a,w,t$. Their weights are
\begin{equation}\label{eq:weights}
 20,\qquad22,\qquad23,\qquad24,\qquad26,
\end{equation}
and $v=v_0$, since the interval of degrees is empty for $x_0=v_0$.

More generally, an element $\varphi\in C_\chi$ is determined by the vector
$\varphi(\bar1)$, which is annihilated by all $z-\chi(z)$ with $z\in\n$.
Conversely, every such vector $\bar\theta$ defines an endomorphism
$\bar u\mapsto u\theta$ of $N_\chi$. The composite of the endomorphisms
defined by $\bar\theta$ and $\bar\theta'$ (first $\bar\theta$, then
$\bar\theta'$) is defined by $\theta\theta'$, which is why the opposite
algebra appears in the definition of $C_\chi$. We define the weight and the
principal symbol of $\varphi$ to be those of $\varphi(\bar1)$.

It remains to see that $v,d,a,w,t$ generate $C_\chi$. The quadratic term in
\eqref{eq:theta} has factors of auxiliary degree between $6$ and $10$. Its
symbol thus vanishes on $\Xi$, while the symbols of $v,d,a,w,t$ restrict to the
five linear coordinates of $\Xi$. Hence the ordered monomials in $v,d,a,w,t$
with exponents at most four have linearly independent symbols. As there are
exactly $\dim C_\chi=5^5$ such monomials (Lemma~\ref{lem:admissible}), they
form a basis of $C_\chi$. The same holds over $R$: here $C_R$ is identified with
the space of vectors in the free $R$-module $N_R$ annihilated by $\mathfrak m$,
that is, with the kernel of the $60$ maps $\bar u\mapsto(z-\chi(z))\bar u$
for $z$ in a basis of $\n$. Its rank at every closed point of
$\operatorname{Spec}R$ is $5^5$ and the monomials give a basis in every
fibre.

\section{The relations of $C_\chi$}\label{sec:fifth}

We now determine the algebra $C_\chi$ by generators and relations. The
commutators of $v,d,a,w,t$ are obtained without much effort, since by weight
reasons they can differ from the brackets \eqref{eq:nilbrackets} only by a few
lower terms. The fifth powers are harder to get, since the weight
filtration alone leaves too many possibilities. We have to use two further
pieces of structure: the central elements of $U(\M)$ whose symbols are $I_2$,
$I_6$ and $I_{26}$ (see \ref{ss:central}) together with an anti-automorphism of $C_R$
coming from a Frobenius form on $u_\chi(\M)$ (see \ref{ss:adjoint}).

\subsection{}
The central elements are obtained from the Casimir element by taking fifth
powers and subtracting suitable elements of the $p$-centre. To control what
happens we need the following general lemma, which says that the leading
correction term behaves like the restricted power of the gradient.

\begin{lemma}\label{lem:correction}
Let $\mathfrak g$ be a restricted Lie algebra over $\mathbf F_5$ with basis
$e_1,\ldots,e_s$ and put $z_i=e_i^5-e_i^{[5]}$. Let $u\in Z(U(\mathfrak
g))$ have homogeneous symbol $f$ of degree $d$. Then $u^5-f(z)$ has PBW degree
at most $5(d-1)+1$ and its symbol $q(f)$ in that degree satisfies
$\nabla q(f)(X)=\nabla f(X)^{[5]}$ whenever $\nabla f$ is defined through a
nondegenerate invariant form.
\end{lemma}

\begin{proof}
The idea is to deform $U(\mathfrak g)$ to $S(\mathfrak g)$ and to observe that
fifth powers are additive and multiplicative to first order in the
deformation parameter. We work in the Rees algebra $\mathcal R=\bigoplus_{m\ge0}U_mh^m$ of the PBW
filtration $(U_m)$ of $U(\mathfrak g)$, where $h$ is a central variable. Put
$E_i=e_ih$. Since $[E_i,E_j]=hE_{[e_i,e_j]}$, every commutator in
$\mathcal R$ is divisible by $h$. Moreover $\mathcal R/h\mathcal R\cong
S(\mathfrak g)$ and $\mathcal R/(h-1)\mathcal R\cong U(\mathfrak g)$. Since
$(\ad e_i)^5=\ad(e_i^{[5]})$ in $U(\mathfrak g)$, the elements
$Z_i=z_ih^5=E_i^5-h^4E_{e_i^{[5]}}$ are central in $\mathcal R$.

\emph{Step 1: the fifth-power map modulo $h^4$.} Consider the map
$F\colon\mathcal R\to\mathcal R/h^4\mathcal R$, $F(c)=c^5+h^4\mathcal R$. We
claim that $F$ is a ring homomorphism. By Jacobson's formula
$(a+b)^5=a^5+b^5+\sum_js_j(a,b)$, where each $s_j$ is a Lie polynomial in
which four commutators occur. As every commutator in $\mathcal R$ is divisible
by $h$, each $s_j(a,b)$ lies in $h^4\mathcal R$. This means that $F$ is additive. Since
$\ad(a^5)=(\ad a)^5$ in any associative algebra of characteristic five, the
element $a^5$ commutes with every $b$ modulo $h^5\mathcal R$. In particular
the image of $F$ is commutative. Now $F(c^2)=F(c)^2$ for every $c$, so
additivity gives
\[
 F(ab+ba)=F((a+b)^2)-F(a^2)-F(b^2)=\bigl(F(a)+F(b)\bigr)^2-F(a)^2-F(b)^2
        =2F(a)F(b).
\]
On the other hand $ab=\tfrac12(ab+ba)+\tfrac12[a,b]$ and
$F(\tfrac12[a,b])\in h^5\mathcal R$. Since $F(\lambda c)=\lambda^5F(c)=\lambda F(c)$ for $\lambda\in\mathbf F_5$,
we obtain $F(ab)=\tfrac12\cdot2F(a)F(b)=F(a)F(b)$, which proves the claim.

\emph{Step 2: the correction term.} Write $u=\tilde f+u'$, where $\tilde f$ is
any ordered expression of $f$ in the basis $e_1,\ldots,e_s$ and $u'$ has
degree less than $d$. In $\mathcal R$ put $\tilde u=uh^d=\tilde f(E)+hw$ with
$w\in\mathcal R$. By Step 1, $F(\tilde u)=F(\tilde f(E))+F(hw)$. Here
$F(hw)=h^5w^5\equiv0$ and $F(\tilde f(E))=f(F(E_1),\ldots,F(E_s))$, because
$F$ is a homomorphism with commutative image. As $F(E_i)=E_i^5\equiv Z_i$
modulo $h^4$, we get
\[
 \tilde u^5-f(Z_1,\ldots,Z_s)=h^4c\qquad\text{for some }c\in\mathcal R.
\]
Setting $h=1$ shows that $u^5-f(z)$ lies in $U_{5d-4}$, that is, it has PBW
degree at most $5(d-1)+1$. Its symbol $q(f)$ in this degree is the image of
$c$ in $\mathcal R/h\mathcal R=S(\mathfrak g)$.

The element $q(f)$ depends only on $f$. For if we replace $\tilde u$ by
$\tilde u+hb$, then $\tilde u^5$ changes by $(hb)^5$ and by Lie words of length five
involving $hb$ at least once. All of these terms lie in $h^5\mathcal R$, so the
class of $c$ modulo $h$ does not change.

\emph{Step 3: identification with the restricted Poisson structure.} The
operation $f\mapsto q(f)$ is defined for every homogeneous $f\in S(\mathfrak g)$
by the construction of Step 2. For $f=e_i$ it gives $q(e_i)=e_i^{[5]}$.
Jacobson's formula, read modulo $h^5$, shows that $q$ satisfies the additivity
rule and the adjoint rule of a restricted Poisson algebra. Comparing fifth
powers of squares gives $q(f^2)=2f^5q(f)$. Hence $q$ is the restricted Poisson
operation on $S(\mathfrak g)$ described by Bao, Ye and Zhang
\cite[Example~6.2 and Proposition~7.1]{BYZ}.

\emph{Step 4: the gradient of $q(f)$.} By \cite[Theorem~8.2]{BYZ} the module
$\Omega=S(\mathfrak g)\otimes\mathfrak g$ of K\"ahler differentials is a
restricted Lie--Rinehart algebra over $S(\mathfrak g)$, whose anchor sends
$df$ to the Hamiltonian derivation $\{f,-\}$ and whose restricted power
satisfies $(df)^{[5]}=d(q(f))$. Fix a point $X$, identified with a linear
function on $\mathfrak g$ through the invariant form, let $\mathfrak m_X$
be its ideal in $S(\mathfrak g)$ and denote by $\Omega_X$ the set of differentials
whose anchor preserves $\mathfrak m_X$. Evaluation at $X$ maps
$\Omega_X/\mathfrak m_X\Omega$ onto the stabiliser of $X$, which is the
centraliser of $X$ in $\mathfrak g$. This map respects restricted powers.
Indeed, for $b\in S(\mathfrak g)$ and $Y\in\Omega$ one has
\[
 (bY)^{[5]}=b^5Y^{[5]}+\bigl(b\{Y,-\}\bigr)^4(b)\,Y,
\]
so $\mathfrak m_X\Omega\cap\Omega_X$ is stable under the restricted power. If
$f$ is invariant, then $\{f,-\}=0$ and therefore $df\in\Omega_X$ for every $X$.
Evaluating $(df)^{[5]}=d(q(f))$ at $X$ gives
$\nabla q(f)(X)=\nabla f(X)^{[5]}$.
\end{proof}

\subsection{}\label{ss:central}
We apply Lemma~\ref{lem:correction} to $\M$. Note that $\M$ is defined
over $\mathbf F_5$. Take $B$-dual bases $(e_i)$, $(e^i)$ of $\M$ defined over $\mathbf F_5$ and put
\[
 U_0=\tfrac12\textstyle\sum_ie_ie^i,\qquad F_0=\operatorname{sym}_2(U_0),
 \qquad U_1=U_0^5-F_0(z),
\]
\[
 F_1=\operatorname{sym}_6(U_1),\qquad U_2=U_1^5-F_1(z),
\]
where $\operatorname{sym}_m$ denotes the symbol in PBW degree $m$. These
three elements are central, since $U_0$ is central and $F_0(z)$, $F_1(z)$ lie
in the $p$-centre. They have PBW degree at most $2,6,26$ and weight at
most $22,26,46$ in $C_R$. By Lemma~\ref{lem:correction} the gradients of their
symbols are $X$, $X^{[5]}$ and $X^{[25]}$. Recall that by Euler's formula a
homogeneous $f$ of degree $m$ satisfies $mf(X)=B(\nabla f(X),X)$. For the
symbol of $U_1$ we have $m=6$, which is $1$ in $\kk$, so this symbol equals
$B(X^{[5]},X)=I_6(X)$. The same argument with $m=26$ shows that the symbol of
$U_2$ is $I_{26}$. The symbol of $U_0$ is $I_2$ by construction.

Next we compute the restrictions of $I_2$ and $I_6$ to the slice. For $x_0$
in \eqref{eq:centraliser} let $c_{x_0}$ denote the function
$\chi\mapsto\chi(x_0)$ on $\Xi$. The symbol of the corresponding generator
of $C_R$ restricts to $c_{x_0}$. Write a point of $\Xi$ as $B(\Delta+s,-)$
with $s\in S$. As $B(\Delta,\Delta)=0$ and $B(S,S)=0$,
\[
 I_2(\Delta+s)=B(\Delta,s)=c_{d_0}\bigl(B(\Delta+s,-)\bigr),
\]
so $I_2$ restricts to $c_{d_0}$. The restriction of $I_6$ to $\Xi$ has weight
$26$ and grading character $26\bmod21$. The only coordinate with these
properties is $c_{t_0}$ and products of two coordinates have weight at
least $40$. Therefore $I_6|_\Xi=\lambda c_{t_0}+\mu$ for scalars $\lambda,\mu$. Here
$\mu=I_6(\Delta)=B(\Delta,D_2)=0$. Comparing differentials at $\Delta$ we
find $dI_6(Y)=B(\Delta^{[5]},Y)=B(D_2,Y)$, which is the differential of
$c_{t_0}$, so $\lambda=1$.

Let us now compare $U_0$ with $d$. Both have weight $22$ and their principal
symbols restrict to the same function $c_{d_0}$ on $\Xi$. So the class of $U_0$
in $C_R$ is $d$ plus terms of lower weight with the grading character
$22\bmod21$. There are no such
terms, because every generator has weight at least $20$. Likewise the class of $U_1$ is $t$.
Since $F_0$ and $F_1$ have coefficients in $\mathbf F_5$ and $z_i$ acts by
$\chi(e_i)^5$, the element $F_0(z)$ acts by $I_2(\chi)^5=\chi(d_0)^5=\sigma_d$
and $F_1(z)$ by $I_6(\chi)^5=\sigma_t$. Hence
\begin{equation}\label{eq:dpower}
 d^5=t+\sigma_d.
\end{equation}

We turn to the commutators. A commutator of two of the five generators has
weight at most $31$, so it is
a linear combination of the generators and $1$. Its leading part is the
bracket \eqref{eq:nilbrackets}, because the quadratic terms in
\eqref{eq:theta} have gradients vanishing on the slice. The grading
characters exclude all lower terms except a possible constant in $[d,v]$.
Centrality of $U_0$ excludes that constant, so
\begin{equation}\label{eq:Cbrackets}
 [v,w]=a,\qquad[a,v]=d,\qquad[a,w]=t,\qquad d,t\ \text{central}.
\end{equation}
The element
\begin{equation}\label{eq:K}
 K=a^2+2dw-2tv
\end{equation}
is central by \eqref{eq:Cbrackets}. The same kind of argument applied to $U_2$
gives the fifth power of $t$. The class of $U_2$ has weight at most
$46$ and grading character $46\bmod21$. The monomials of this weight and
character are $a^2$, $dw$, $tv$ and centrality forces their coefficients to
be proportional to those of $K$. Thus there is $\kappa\in\kk$ with
\begin{equation}\label{eq:tpower}
 t^5=\kappa K+\sigma_t.
\end{equation}

\subsection{}\label{ss:adjoint}
For the fifth power of $a$ the central elements are not enough. We also
need a symmetry which distinguishes $a$ from the other generators. It is
provided by the adjoint with respect to a suitable Frobenius pairing on $N_R$.
Let $\tau$ be the antipode of $U(\M)$ composed with the auxiliary grading
automorphism at $-1$, so that $\tau(X)=-(-1)^iX$ for $X\in\M_i$. It preserves
the ideal generated by the $z-\chi(z)$, $z\in\n$ and acts on $R$ by
$\sigma_a\mapsto-\sigma_a$, fixing the other four variables. Thus $\tau$ is a
semilinear anti-involution of the reduced enveloping algebra $U_R$ over $R$.
Let $\operatorname{tr}$ extract the top ordered PBW coefficient of $U_R$.
The trace of $\ad X$ vanishes for every $X\in\M$, because $\M=[\M,\M]$. It follows that
the top coefficient is a symmetric Frobenius form
\cite[Proposition~1.2]{FP}. The argument holds over $R$, because the top
coefficient of $Xu-uX$ for a generator $X$ is $\operatorname{tr}(\ad X)$
times a lower coefficient. In the local Frobenius algebra $u_{\xi_0}(\n)$ let
$s_\n$ be the ordered product of the fourth powers of the elements
$z-\xi_0(z)$ for a basis of $\n$. As $\n$ is nilpotent, $s_\n$ spans the
two-sided socle and $\mathfrak ms_\n=s_\n\mathfrak m=0$. On $N_R$ put
\begin{equation}\label{eq:pairing}
 \langle\bar u,\bar u'\rangle=\operatorname{tr}\bigl(\tau(u)u's_\n\bigr).
\end{equation}
This is well defined and nondegenerate: right multiplication by $s_\n$
identifies $N_R$ with $U_Rs_\n$ by freeness over $u_{\xi_0}(\n)$ and the
Frobenius pairing is perfect. Moreover
$\langle Xu,u'\rangle=\langle u,\tau(X)u'\rangle$, so taking adjoints is a
semilinear anti-automorphism of $C_R$.

\begin{lemma}\label{lem:adjsign}
Let $\phi\in C_R$ have weight at most $b$ and principal symbol $F$ in weight
$b$. Then its adjoint $\phi^*$ has weight at most $b$ and principal symbol
$(-1)^bF$.
\end{lemma}

\begin{proof}
We first describe the pairing \eqref{eq:pairing} on monomials. Let $u$ and
$u'$ be ordered monomials in the $65$ complementary basis vectors, with all
exponents at most four. By the definition of $\tau$, the element $\tau(u)$ is
$(-1)^{\mathrm{wt}(u)}$ times the product of the same factors in the reverse
order. When $\tau(u)u'$ is rewritten in the ordered PBW basis, its leading
term is the ordered monomial whose exponent vector is the sum of those of $u$
and $u'$. The other terms come from commutators. Each commutator lowers the weight
by $21$.
Corrections from the restricted relations $y^5=y^{[5]}+\chi(y)^5$ do not
raise the weight. Multiplying by $s_\n$ and applying $\operatorname{tr}$ picks out
the coefficient of the ordered monomial in which all $65$ exponents are equal
to four. Let $\varpi$ be the weight of this monomial. Then
$\langle\bar u,\bar u'\rangle=0$ whenever $\mathrm{wt}(u)+\mathrm{wt}(u')<\varpi$.
If $\mathrm{wt}(u)+\mathrm{wt}(u')=\varpi$, the pairing is
$(-1)^{\mathrm{wt}(u)}$ times a unit when the exponent vectors of $u$ and
$u'$ are complementary and zero otherwise. In other words, the pairing is
compatible with the weight filtration of $N_R$ and the induced pairing
between the components of weights $k$ and $\varpi-k$ of the associated graded
module is perfect.

Now let $\phi\in C_R$ have weight at most $b$ and principal symbol $F$.
With the convention of Section~\ref{sec:whittaker}, $\phi(\bar u)=u\theta$,
where $\bar\theta=\phi(\bar1)$ has weight at most $b$ and principal symbol
$F$. In particular $\phi$ raises the weight of
every element of $N_R$ by at most $b$. By
definition of the adjoint, $\langle\phi\bar u,\bar u'\rangle=
\langle\bar u,\phi^*\bar u'\rangle$ for all $u,u'$. If
$\mathrm{wt}(u)+\mathrm{wt}(u')<\varpi-b$, the left side vanishes. The graded
pairing being perfect, it follows that $\phi^*$ also raises weights by at most
$b$. When $\mathrm{wt}(u)+\mathrm{wt}(u')=\varpi-b$, only leading terms
contribute. The left side is then
$(-1)^{\mathrm{wt}(u)+b}$ times the top coefficient of the leading part of
$uFu'$, while the right side is $(-1)^{\mathrm{wt}(u)}$ times the top
coefficient of the leading part of $uGu'$, where $G$ is the principal symbol
of $\phi^*$ in weight $b$. As leading parts commute, perfectness of the graded
pairing gives $G=(-1)^bF$.
\end{proof}

The auxiliary grading acts on the trace and on $s_\n$ by scalars, which
cancel in forming adjoints. Hence the adjoint commutes with $\mu_{21}$. No lower
monomial has the grading character of any of the weights \eqref{eq:weights},
so by Lemma~\ref{lem:adjsign} the adjoint is
\begin{equation}\label{eq:adjoint}
 v\mapsto v,\qquad d\mapsto d,\qquad a\mapsto-a,\qquad w\mapsto w,\qquad
 t\mapsto t.
\end{equation}

\subsection{}
We are now ready to find the remaining fifth powers. We shall see that $a^5$ and $w^5$
are central, so we first describe the central elements of small
degree in the enveloping algebra of the Lie algebra spanned by the generators.

\begin{lemma}\label{lem:centralLie}
Let $\mathfrak c$ be the Lie algebra with basis $v,d,a,w,t$ and brackets
\eqref{eq:Cbrackets}. Every central element of $U(\mathfrak c)$ of PBW
degree less than five is a polynomial in $d$, $t$ and $K$.
\end{lemma}

\begin{proof}
For the leading symbol $F$ of such an element, centrality gives
\[
 -dF_a+aF_w=0,\qquad dF_v+tF_w=0,\qquad -aF_v-tF_a=0,
\]
the subscripts denoting partial derivatives. Expand $F$ in powers of $w$ as
$F=\sum_{k\le m}F_kw^k$ with $F_k\in\kk[v,d,a,t]$ and $F_m\ne0$. Comparing
coefficients of $w^k$, the first two equations become
$dF_{k,a}=(k+1)aF_{k+1}$ and $dF_{k,v}=-(k+1)tF_{k+1}$. For $k=m$ the right-hand sides vanish. As all
degrees are less than five, $F_m$ is then independent of $a$ and $v$. We now
go down through the powers of $w$. For $k=m-1$ the first recursion gives
$F_{m-1}=(ma^2/(2d))F_m$ plus a term not involving $a$. Applying it once more
for $k=m-2$, one finds that the coefficient of $a^4$ in $F_{m-2}$ is
$\binom m2F_m/(4d^2)$. The term not involving $a$ in $F_{m-1}$ contributes
only to $a$-degree at most two. The second recursion produces in the same way
the corresponding terms in $tv/d$. Suppose $m=3$ or $m=4$. Then $F_{m-2}$ has
degree at most $4-(m-2)<4$, so it cannot contain $a^4$ with a nonzero
coefficient. Hence $F_m=0$ for $m=3,4$. For $m=1,2$ comparison of the coefficients of $a^{2m}$ gives
$d^m\mid F_m$ and subtracting a polynomial multiple of $K^m$ lowers $m$. For
$m=0$ the equations give $F\in\kk[d,t]$. This proves the statement for
symbols. Subtracting the same polynomial in $d,t,K$ and inducting on the PBW
degree proves it in general.
\end{proof}

\begin{proposition}\label{prop:presentation}
There are constants $\kappa,\gamma\in\kk$ such that $C_R$ is presented by the
generators $v,d,a,w,t$, the brackets \eqref{eq:Cbrackets} and the relations
\begin{equation}\label{eq:relations}
 v^5=\sigma_v,\qquad a^5=\sigma_a,\qquad w^5=\sigma_w+\gamma t^3,\qquad
 d^5=t+\sigma_d,\qquad t^5=\kappa K+\sigma_t.
\end{equation}
\end{proposition}

\begin{proof}
The relations for $d^5$ and $t^5$ are \eqref{eq:dpower} and
\eqref{eq:tpower}. The leading fifth power of \eqref{eq:theta} is its
character scalar, since the quadratic factors have zero character and
$x_0^{[5]}$ contributes a term of lower weight. Therefore $a^5-\sigma_a$ has
weight at most $115-21=94$ and $w^5-\sigma_w$ at most $120-21=99$. Both are
central. To see this, note that for a generator $x$ we have $\ad(x^5)=(\ad x)^5$ and by
\eqref{eq:Cbrackets} the derivation $(\ad x)^5$ kills all five generators. In
characteristic five $(\ad x)^5$ is again a derivation, hence it vanishes on
all of $C_R$. The PBW
expansions of $a^5-\sigma_a$ and $w^5-\sigma_w$ in the generators have degree at most four, since the least
generator weight is $20$. A commutator with a generator neither raises this
degree nor creates a fifth power. Hence they are also central in $U(\mathfrak c)$.
Now Lemma~\ref{lem:centralLie} applies. No variable of $R$ has weight below
$100$. Since $d,t,K$ have weights $22,26,46$, the monomials of weight at most
$94$ or $99$ with grading characters $115$ or $120$ modulo $21$ give
\[
 a^5-\sigma_a=c_1t^2+c_2dtK,\qquad w^5-\sigma_w=\gamma t^3 .
\]
By \eqref{eq:adjoint} the left side of the first identity is odd under the
adjoint and its right side is even, so $c_1=c_2=0$. Finally $v=v_0$ and
$v_0^{[5]}=0$, since $v_0^{[5]}$ centralises $\Delta$ and would have
auxiliary degree five, which does not occur in \eqref{eq:centraliser}. The
relations \eqref{eq:Cbrackets} and \eqref{eq:relations} reduce every product
to the $5^5$ ordered monomials, which form a basis of $C_R$, so they present
$C_R$.
\end{proof}

\section{Nonsemisimplicity}\label{sec:nonss}

With the presentation of Proposition~\ref{prop:presentation} at hand, the
proof of Theorem~\ref{thm:nonss} is short. The point is that the relation
$d^5=t+\sigma_d$ links the two central generators $d$ and $t$. This allows
us to write down a derivation of $C_\chi[d^{-1}]$ that does not vanish on the
centre.

\begin{proposition}\label{prop:corner}
For every $\chi\in\Xi$ the algebra $C_\chi$ is nonsemisimple.
\end{proposition}

\begin{proof}
Suppose $C_\chi$ is semisimple. The central element $d$ is nonzero by the
PBW basis. It is therefore invertible on some nonzero direct factor $C'$ of
$C_\chi$. In fact $C'$ is just the localisation $C_\chi[d^{-1}]$. On $C'$ we
define
\begin{equation}\label{eq:derivation}
 \partial(d)=d,\qquad\partial(v)=v,\qquad\partial(a)=\partial(t)=0,\qquad
 \partial(w)=-w+(t/d)v.
\end{equation}
One checks directly that $\partial$ respects \eqref{eq:Cbrackets}:
\begin{gather*}
 \partial([a,v])=[a,v]=d,\qquad \partial([v,w])=[v,w]-[v,w]=0,\\
 \partial([a,w])=-[a,w]+(t/d)[a,v]=-t+t=0.
\end{gather*}
It also kills $K$, since
$\partial(K)=2\bigl(dw+d(-w+(t/d)v)\bigr)-2tv=0$ and the derivatives of $d^5$, $v^5$, $a^5$, $t^5$ vanish.
The only relation which needs a little care is the one for $w^5$. For a
derivation in characteristic five the identity
$\partial(w^5)=(\ad w)^4\partial(w)$ holds. Here $(\ad w)^4\partial(w)=0$ because
$(\ad w)^3v=0$ and $t/d$ is central. Thus $\partial$ preserves
\eqref{eq:relations} and is a derivation of $C'$. But every derivation of a
finite-dimensional semisimple algebra over $\kk$ is inner and therefore
kills the centre, whereas $\partial(d)=d\ne0$. This contradiction completes the proof.
\end{proof}

\begin{proof}[Proof of Theorem~\ref{thm:nonss}]
By Lemma~\ref{lem:admissible}, $u_\chi(\M)$ is a matrix algebra over
$C_\chi$, so Proposition~\ref{prop:corner} shows that $u_\chi(\M)$ is not
semisimple for $\chi\in\Xi$. Since automorphisms of $\M$ induce isomorphisms
of reduced enveloping algebras, the same holds for every $\chi$ in
$\Aut\M\cdot\Xi$, which is dense in $\M^*$ by Lemma~\ref{lem:dense}. But the
set of characters with semisimple reduced enveloping algebra is open
\cite[Proposition~4.2(2)]{PS}. Being disjoint from a dense set, it must be
empty. If some coadjoint stabiliser
were a torus, \cite[Theorem~4.4]{PS} would give a nonempty open set of such
characters, which we have just ruled out.
\end{proof}

\section{Simple modules and the first Kac--Weisfeiler conjecture}\label{sec:kw1}

It remains to prove Theorem~\ref{thm:kw1}. For this we use the presentation of
$C_\chi$ to bound the dimensions of its simple modules.

\begin{lemma}\label{lem:Csimple}
Every simple $C_\chi$-module has dimension at most five.
\end{lemma}

\begin{proof}
Let $E$ be a simple $C_\chi$-module. By Schur's lemma the central elements $d$, $t$, $K$ act
on $E$ by scalars, which we denote by the same letters. If $d\ne0$, then
\eqref{eq:K} expresses $w$ through $a$ and $v$. Thus $E$ is generated by $a$
and $v$. Here $[a,v]=d$ is a nonzero scalar and $a^5,v^5$ are scalars by
\eqref{eq:relations}, so $d^{-1}a$ and $v$ generate a quotient of a
truncated Weyl algebra. As the latter is isomorphic to $\mathrm{Mat}_5(\kk)$,
we get $\dim E=5$. If $d=0$
and $t\ne0$, the same argument with the pair $a,w$ and $[a,w]=t$ applies,
$v$ being expressed through $a$ by \eqref{eq:K}. If $d=t=0$, then $a$ is
central by \eqref{eq:Cbrackets} and acts by a scalar. If this scalar is
nonzero, $v$ and $w$ form a Weyl pair with scalar fifth powers, and
$\dim E=5$. Otherwise $C_\chi$ acts through a commutative quotient and
$\dim E=1$.
\end{proof}

\begin{proof}[Proof of Theorem~\ref{thm:kw1}]
Since $u_\chi(\M)\cong\mathrm{Mat}_{5^{60}}(C_\chi)$ by
Lemma~\ref{lem:admissible}, the simple $u_\chi(\M)$-modules have dimension
$5^{60}$ times the dimensions of the simple $C_\chi$-modules. By
Lemma~\ref{lem:Csimple}, every simple $u_\chi(\M)$-module with $\chi\in\Xi$
therefore has dimension at most $5^{61}$. As automorphisms of $\M$ induce isomorphisms of
reduced enveloping algebras, the same holds for $\chi$ in the dense set $\Aut\M\cdot\Xi$. The set of characters
$\chi$ for which $u_\chi(\M)$ has a simple module of dimension $M(\M)$ is a
nonempty open subset of $\M^*$ \cite[Proposition~4.2(1)]{PS}, so it meets
$\Aut\M\cdot\Xi$ and $M(\M)\le5^{61}$. On the other hand
$M(\M)\ge5^{(125-\ind\M)/2}=5^{61}$ by Proposition~\ref{prop:index} and
\cite[Theorem~5.4(2) and Remark~1 following it]{PS}. Thus $M(\M)=5^{61}$. The last assertion now follows from Zassenhaus's
equality $5^{125}=[\Frac Z:\Frac Z_p(\M)]\,M(\M)^2$.
\end{proof}

\begin{remark}
On the dense set $\Aut\M\cdot\Xi$ every simple $u_\chi(\M)$-module has
dimension $5^{60}$ or $5^{61}$ and the second value occurs exactly when $C_\chi$
has a simple module of dimension five. By the proof of
Lemma~\ref{lem:Csimple} this happens unless $d$, $t$ and $a$ all act by zero.
\end{remark}

\subsection*{Acknowledgement}
It is a pleasure to thank Alexander Premet for useful and stimulating discussions.

\end{document}